\documentclass[preprint,11pt,number,nopreprintline]{elsarticle}
\usepackage[T1]{fontenc}
\usepackage{lmodern}
\usepackage{amsmath,amssymb}

\usepackage{amsthm}
\usepackage{geometry}
\usepackage{microtype}
\usepackage{xurl}
\usepackage[hidelinks]{hyperref}
\journal{Discrete Mathematics}
\biboptions{sort&compress}
\hypersetup{pdftitle={Series transformations with r-Stirling and r-Lah numbers},
  pdfauthor={Hamud Ahmed and Ayhan Dil},
  pdfkeywords={r-Stirling numbers, r-Lah numbers, series transformations,
    hyperharmonic numbers, Cauchy polynomials, set partitions},pdflang={en}}
\numberwithin{equation}{section}
\theoremstyle{plain}
\newtheorem{thrm}{Theorem}[section]
\newtheorem{prpstn}[thrm]{Proposition}
\newtheorem{crllr}[thrm]{Corollary}
\theoremstyle{definition}
\newtheorem{rmrk}[thrm]{Remark}
\newtheorem*{recall}{Note}
\allowdisplaybreaks[1]
\newcommand{\first}[2]{{\genfrac{[}{]}{0pt}{}{#1}{#2}}}
\newcommand{\second}[2]{{\genfrac{\{}{\}}{0pt}{}{#1}{#2}}}
\newcommand{\lah}[2]{{\genfrac{\lfloor}{\rfloor}{0pt}{}{#1}{#2}}}
\newcommand{\fall}[2]{#1^{\underline{#2}}}
\newcommand{\rise}[2]{#1^{\overline{#2}}}
\newcommand{\hc}{\widehat{c}}
\newcommand{\Lag}{\operatorname{Lag}}
\newcommand{\Nzero}{\mathbb{N}_0}
\newcommand{\C}{\mathbb{C}}

\begin{document}
\begin{frontmatter}
\title{Series transformations with $r$-Stirling and $r$-Lah numbers}
\author[akd]{Hamud Ahmed}
\ead{hamud199313@gmail.com}
\author[akd]{Ayhan Dil\corref{cor}}
\ead{adil@akdeniz.edu.tr}
\cortext[cor]{Corresponding author.}
\ifdefined\affiliation
  \affiliation[akd]{organization={Department of Mathematics, Akdeniz University},
    postcode={07058}, city={Antalya}, country={Turkey}}
\else
  \address[akd]{Department of Mathematics, Akdeniz University,
    07058 Antalya, Turkey}
\fi

\begin{abstract}
We give two-parameter forms of both $r$-Stirling transforms and the
$r$-Lah transform using exponential generating functions. The unsigned
first-kind transform carries each second-kind $r$-Stirling column to the
corresponding $r$-Lah column.

The inversion formulas relate derivatives of monomials to hyperharmonic
numbers of complex order and to generalized Laguerre polynomials. For
negative integer orders, we interpret two alternating sums by counting
$r$-partitions with a singleton last block and partitions into lists
whose last list begins with its least element.

With Cauchy polynomials of the second kind as column weights, the
Stirling expansion gives shifted power moments and the Lah expansion
gives signed translates of first-kind Cauchy polynomials. Weighted
moments yield hyperharmonic diagonals. We show how alternating Lah and
Laguerre transforms reflect the hyperharmonic order and why two
transforms of the Jacobsthal numbers have the same three column weights.
\end{abstract}

\end{frontmatter}
\thispagestyle{plain}

\section{Introduction}\label{sec:intro}

Expanding powers in falling factorials~\cite{C} leads to the classical
Stirling transformations~\cite{B6,B8,G1}. In the same basis, shifted
powers have Broder's $r$-Stirling numbers of the second kind as
coefficients~\cite{Br}. The corresponding expansion of suitably shifted
rising factorials gives the $r$-Lah numbers of Nyul and
R\'acz~\cite{NR}.

In Section~\ref{sec:main} we use the column generating functions to
derive three special cases of the Hsu--Shiue
transformations~\cite{HS,Maier}. The formulas hold for arbitrary
sequences and two independent complex parameters $\lambda$ and $\mu$. At
$r=0$ they reduce to the classical transformations.

In the unweighted case the signed first-kind $r$-Stirling transform
inverts the second-kind transform. The unsigned first-kind transform
replaces each second-kind column by the corresponding $r$-Lah column,
preserving its coefficient. This convolution of Nyul and
R\'acz~\cite[Corollary~3.1]{NR} relates two counts of restricted
partitions in \eqref{lah-tail-link}. In \eqref{cauchy-composition} it
takes power moments to rising factorial moments and thereby relates the
two kinds of Cauchy polynomials. In \eqref{jac-link} it accounts for the
same three column weights in two transforms of the Jacobsthal numbers.

Applied to derivatives of monomials, Stirling inversion leads to
hyperharmonic numbers of complex order and Lah inversion to generalized
Laguerre polynomials (Section~\ref{sec:hyp}).

At a nonnegative integer below its degree, a falling factorial vanishes
and its derivative is a signed product of two factorials. These products
give the alternating sums at negative integer orders. After
normalization the sums count restricted partitions into sets and into
lists. With blocks and lists ordered by increasing minima, a
decomposition into cycles relates the size of the last block to the
number of left-to-right minima in the last list.

Integrating the factorial expansions gives the Cauchy polynomial
identities in Section~\ref{sec:cauchy}. Melzak's formula introduces a
reciprocal weight in the $r$-Lah sum. A beta integral accounts for the
same hyperharmonic diagonal in both transforms of the $p$-Cauchy numbers
of the second kind.

Replacing $r$-Lah coefficients by Laguerre coefficients increases both
the argument of the transformed Cauchy polynomial and the reflected
hyperharmonic order by one. Section~\ref{sec:lah} gives two proofs of
the reflection formula.

The characteristic roots of the Jacobsthal recurrence differ by three.
This accounts for the three columns in Section~\ref{sec:jac}, where we
give a counting interpretation of the coefficients for any number of
columns and evaluate two further transforms in terms of Laguerre
polynomials.

\section{The three series transformations}\label{sec:main}

\subsection{Notation and generating functions}

Write $\Nzero=\{0,1,2,\ldots\}$. Unless otherwise specified,
$r,n,k\in\Nzero$. We use the shifted indexing convention
\[
 \first{n}{k}_r,\qquad \second{n}{k}_r,\qquad \lah{n}{k}_r
\]
for the unsigned $r$-Stirling numbers of the first kind, the $r$-Stirling
numbers of the second kind, and the $r$-Lah numbers, respectively.

On $\{1,\ldots,n+r\}$ they count permutations with $k+r$ cycles,
partitions into $k+r$ blocks and partitions into $k+r$ linearly ordered
blocks. The first $r$ elements lie in distinct cycles or blocks, and
the collection of cycles or blocks is unordered. We call the first $r$
elements distinguished and refer to linearly ordered blocks as lists.
For the Stirling arrays see~\cite{Br,Ca1,Ca2,M,MI}, and for the Lah
numbers see~\cite{L1,L2,NR}.

All three arrays vanish for $k>n$ and equal $1$ at $(0,0)$. We omit
the subscript when $r=0$. The signed first-kind numbers are
$(-1)^{n-k}\first{n}{k}_r$. We set $0^0=1$ and use the usual conventions
for empty sums and products. The expansion of shifted powers in falling
factorials is~\cite{Br}
\begin{equation}\label{basis}
 (r+y)^n=\sum_{k=0}^n\second{n}{k}_r\fall{y}{k},
 \qquad \fall{y}{k}=\prod_{i=0}^{k-1}(y-i).
\end{equation}
We also write $\rise{x}{k}=\prod_{i=0}^{k-1}(x+i)$ and
$\binom{x}{k}=\fall{x}{k}/k!$.

For fixed $k$, Broder~\cite{Br} gives the exponential generating
functions \eqref{gf1rs} and \eqref{gf2rs} for the two kinds of
$r$-Stirling numbers, and Nyul and R\'acz~\cite{NR} give
\eqref{gfrl} for the $r$-Lah numbers.
\begin{align}
 \sum_{n\ge k} \first{n}{k}_r\frac{t^n}{n!}
  &=\frac{(-\log(1-t))^k}{k!(1-t)^r}, \label{gf1rs}\\
 \sum_{n\ge k} \second{n}{k}_r\frac{t^n}{n!}
  &=e^{rt}\frac{(e^t-1)^k}{k!}, \label{gf2rs}\\
 \sum_{n\ge k} \lah{n}{k}_r\frac{t^n}{n!}
  &=\frac{1}{k!(1-t)^{2r}}\left(\frac{t}{1-t}\right)^k. \label{gfrl}
\end{align}
The $k$ components without distinguished elements form an unordered
collection of cycles, nonempty sets or nonempty lists. A distinguished
element fixes the start of a cycle, belongs to a set or splits a list
into two possibly empty lists. The $r$ distinguished elements therefore
contribute the factors $(1-t)^{-r}$, $e^{rt}$ and $(1-t)^{-2r}$,
respectively.

Expanding \eqref{gf2rs} and \eqref{gfrl} gives Broder's finite
difference formula~\cite{Br} and the explicit formula of Nyul and
R\'acz~\cite{NR}, respectively.
\begin{align}
 \second{n}{k}_r&=\frac{1}{k!}\sum_{j=0}^k(-1)^{k-j}\binom{k}{j}(r+j)^n,
 \label{fd}\\
 \lah{n}{k}_r&=\frac{n!}{k!}\binom{n+2r-1}{n-k}\qquad(0\le k\le n).
 \label{lah-explicit}
\end{align}

The corresponding expansions of rising factorials in ordinary
powers and in falling factorials are given by Broder~\cite{Br}
and Nyul and R\'acz~\cite[Theorem~3.2]{NR}, respectively.
\begin{align}
 \rise{(x+r)}{n}
  &=\sum_{k=0}^n\first{n}{k}_r x^k,\label{first-basis}\\
 \rise{(x+2r)}{n}
  &=\sum_{k=0}^n\lah{n}{k}_r\fall{x}{k}.\label{lah-basis}
\end{align}
Replace $x$ by $x+r$ in \eqref{first-basis} and expand each power by
\eqref{basis}. Comparison with \eqref{lah-basis} gives the convolution
below.

\subsection{Series transformations}

Let $R(\alpha,\beta;\gamma)$ denote the matrix of coefficients in
\[
 \prod_{i=0}^{n-1}(x-i\alpha)
 =\sum_{k=0}^n R(\alpha,\beta;\gamma)_{n,k}
   \prod_{i=0}^{k-1}(x-\gamma-i\beta).
\]
A zero step gives ordinary powers. In particular, \eqref{basis}
corresponds to the second-kind matrix $R(0,1;r)$.

Maier's product formula~\cite[Theorem~4.14(i)]{Maier} takes the form
\[
 R(\alpha,\beta;\gamma)R(\beta,\delta;\eta)
 =R(\alpha,\delta;\gamma+\eta).
\]
It follows by expanding each polynomial of the intermediate basis
in the final basis, with $x-\gamma$ as the new variable. In particular,
\[
\begin{aligned}
 R(1,0;-r)\,R(0,1;r) &= I,\\
 R(-1,0;r)\,R(0,1;r) &= R(-1,1;2r).
\end{aligned}
\]
The first product gives Stirling inversion. In the second, the first
factor is the unsigned first-kind matrix.

\begin{recall}[$r$-Lah convolution]
For $0\le k\le n$, the second product gives the convolution
of Nyul and R\'acz~\cite[Corollary~3.1]{NR}
\begin{equation}\label{prod}
 \lah{n}{k}_r=\sum_{j=k}^n \first{n}{j}_r\second{j}{k}_r.
\end{equation}
\end{recall}

Ma and Wang~\cite{MW} used Riordan arrays to obtain four pairs of
$r$-Stirling identities, including formulas for hyperharmonic numbers.
For our applications we weight entry $(n,k)$ of the signed first-kind,
second-kind and $r$-Lah matrices by $\lambda^{n-k}\mu^k$.

Theorem~\ref{thm:main} follows by rescaling Maier's exponential Riordan
representation~\cite[Eqs.~(4.44)--(4.45)]{Maier} of the Hsu--Shiue
matrices~\cite{HS}. We derive these $r$-extensions of Boyadzhiev's
formulas~\cite{B8} directly from \eqref{gf1rs}--\eqref{gfrl}.

We work in $\C[[t]]$. Each series substituted into $f$ has zero
constant term, so only finitely many terms contribute to each
coefficient. If $f$ is analytic at the origin, the identities also
hold in a neighborhood of the origin.

\begin{thrm}\label{thm:main}
Let $f(t)=\sum_{k\ge0}a_k t^k/k!$ and let $\lambda,\mu\in\C$. Then
\begin{align}
 \frac{1}{(1+\lambda t)^r}
 f\!\left(\frac{\mu}{\lambda}\log(1+\lambda t)\right)
 &=\sum_{n\ge0}\frac{t^n}{n!}
   \sum_{k=0}^n \first{n}{k}_r(-\lambda)^{n-k}\mu^k a_k,
 \label{RS1}\\
 e^{r\lambda t} f\!\left(\frac{\mu}{\lambda}(e^{\lambda t}-1)\right)
 &=\sum_{n\ge0}\frac{t^n}{n!}
   \sum_{k=0}^n \second{n}{k}_r\lambda^{n-k}\mu^k a_k,
 \label{RS11}\\
 \frac{1}{(1-\lambda t)^{2r}}
 f\!\left(\frac{\mu t}{1-\lambda t}\right)
 &=\sum_{n\ge0}\frac{t^n}{n!}
   \sum_{k=0}^n \lah{n}{k}_r\lambda^{n-k}\mu^k a_k.
 \label{RL}
\end{align}
At $\lambda=0$, both quotients involving $\lambda$ are interpreted
by their formal limits, so all three left-hand sides equal $f(\mu t)$.
\end{thrm}

\begin{proof}
For $\lambda\ne0$, replace $t$ by $-\lambda t$ in \eqref{gf1rs} and by
$\lambda t$ in \eqref{gf2rs} and \eqref{gfrl}. Multiply the first
identity by $a_k(-\mu/\lambda)^k$ and the other two by $a_k(\mu/\lambda)^k$,
then sum over $k$. Each coefficient is a polynomial in $\lambda$ and
$\mu$. At $\lambda=0$ only the term $k=n$ survives, giving $f(\mu t)$.
\end{proof}

To determine the effect of the weights on inversion, put
\[
 b_j=\sum_{k=0}^j\second{j}{k}_r\lambda^{j-k}\mu^k a_k.
\]
Then
\[
\begin{aligned}
 \sum_{j=0}^n\first{n}{j}_r(-\lambda)^{n-j}b_j
    &=\mu^n a_n,\\
 \sum_{j=0}^n\first{n}{j}_r\lambda^{n-j}b_j
    &=\sum_{k=0}^n\lah{n}{k}_r\lambda^{n-k}\mu^k a_k.
\end{aligned}
\]
Since $\lambda^{n-k}\mu^k$ is independent of $j$, the inner sums reduce
to Stirling inversion and \eqref{prod}, respectively.

With $\lambda=\mu=1$, the second identity gives \eqref{lah-tail-link},
\eqref{cauchy-composition} and \eqref{jac-link} when $a_k$ denotes, in
turn, the factorial weights in \eqref{tail} (zero for $k\le m$), the
polynomials in \eqref{cauchy-p} and the column weights in \eqref{jac}.

\begin{crllr}[Classical transformations, $r=0$]\label{cor:base}
Theorem~\ref{thm:main} gives the classical identities \cite{B8}
\begin{align*}
 f\!\left(\frac{\mu}{\lambda}\log(1+\lambda t)\right)
 &=\sum_{n\ge0}\frac{t^n}{n!}\sum_{k=0}^n (-1)^{n-k}\first{n}{k}\lambda^{n-k}\mu^k a_k,\\
 f\!\left(\frac{\mu}{\lambda}(e^{\lambda t}-1)\right)
 &=\sum_{n\ge0}\frac{t^n}{n!}\sum_{k=0}^n \second{n}{k}\lambda^{n-k}\mu^k a_k,\\
 f\!\left(\frac{\mu t}{1-\lambda t}\right)
 &=\sum_{n\ge0}\frac{t^n}{n!}\sum_{k=0}^n \lah{n}{k}\lambda^{n-k}\mu^k a_k.
\end{align*}
\end{crllr}

\section{Hyperharmonic numbers and their \texorpdfstring{$r$}{r}-Stirling and \texorpdfstring{$r$}{r}-Lah transforms}\label{sec:hyp}

\subsection{The order parameter}

Let $H_0=0$ and $H_n=\sum_{j=1}^n 1/j$ for $n\ge1$. We set
$h_0^{(p)}=0$ for every order $p$ and $h_n^{(0)}=1/n$ for $n\ge1$.
For positive integers $n$ and $p$, the hyperharmonic numbers are
defined recursively by~\cite{CG,DM}
\[
 h_n^{(p)}=\sum_{j=1}^n h_j^{(p-1)},\qquad h_n^{(1)}=H_n.
\]
For $p\in\C$ we define $h_n^{(p)}$ by the generating function
\begin{equation}\label{gfHH}
 \sum_{n\ge0} h_n^{(p)}t^n
 =\frac{-\log(1-t)}{(1-t)^p}.
\end{equation}
Differentiating the binomial series for $(1-t)^{-p}$ with respect
to $p$ and comparing coefficients in \eqref{gfHH}, we obtain~\cite{CeH}
\begin{equation}\label{dh}
 n!h_n^{(p)}=\frac{d}{dp}\rise{p}{n}.
\end{equation}
In particular, $h_n^{(p)}$ is a polynomial in $p$ of degree $n-1$ for
$n\ge1$.

For $m\in\Nzero$ and $n\ge1$, the coefficient of $t^n$ in
$-(1-t)^m\log(1-t)$ gives
\begin{equation}\label{negative}
 h_n^{(-m)}
  =\sum_{i=0}^{\min(m,n-1)}\frac{(-1)^i}{n-i}\binom{m}{i}.
\end{equation}
If $n>m$, the product $\rise{p}{n}$ has a simple zero at $p=-m$.
Only the term obtained by differentiating the factor $p+m$
contributes to \eqref{dh} at this point. Thus
\begin{equation}\label{negative-tail}
 h_n^{(-m)}=\frac{(-1)^m m!(n-m-1)!}{n!}
           =\frac{(-1)^m m!}{\fall{n}{m+1}}.
\end{equation}
For $m\ge1$, these formulas agree with Dil and
Muniro\u{g}lu~\cite[p.~419, Definition~25 and Remark~26]{DMi}.
In particular, \eqref{negative} gives $h_1^{(-m)}=1$.
The terms with $1\le n\le m$ account for the correction in the inverse
sum at order $-m$.

\begin{recall}[$r$-Stirling and $r$-Lah transforms]
For sequences $(a_n)_{n\ge0}$ and $(b_n)_{n\ge0}$, Broder's
orthogonality relations~\cite[Theorems~5 and~6]{Br} give the
following inversion pairs in our shifted notation.
\begin{align}
 b_n=\sum_{k=0}^n \second{n}{k}_r a_k
 &\iff a_n=\sum_{k=0}^n (-1)^{n-k}\first{n}{k}_r b_k,\label{inv}\\
 b_n=\sum_{k=0}^n \first{n}{k}_r a_k
 &\iff a_n=\sum_{k=0}^n(-1)^{n-k}\second{n}{k}_r b_k.\label{uinv}
\end{align}
Equation \eqref{inv} also follows from Cereceda~\cite[Eq.~(8)]{CeC}
by setting $x=r$. To obtain \eqref{uinv}, replace $a_n$ and $b_n$
in \eqref{inv} by $(-1)^n b_n$ and $(-1)^n a_n$, respectively.

The corresponding inversion formula for the $r$-Lah numbers is
given by Nyul and R\'acz~\cite[Theorem~3.12]{NR}.
\begin{equation}\label{lah-inv}
 b_n=\sum_{k=0}^n \lah{n}{k}_r a_k
 \iff a_n=\sum_{k=0}^n(-1)^{n-k}\lah{n}{k}_r b_k.
\end{equation}
Thus multiplying each entry of the $r$-Lah matrix by $(-1)^{n-k}$ gives
its inverse.
\end{recall}

To vary the order while keeping $r$ fixed, write $p=r-q$ with $q\in\C$
and apply the first formula of Theorem~\ref{thm:main}.

\begin{prpstn}\label{prop:hh}
For $n\ge1$ and $q\in\C$,
\begin{align}
 n!h_n^{(r-q)}
   &=\sum_{k=1}^n(-1)^{k+1}\first{n}{k}_r\,kq^{k-1}, \label{hhf}\\
 nq^{n-1}
   &=\sum_{k=1}^n(-1)^{k+1}\second{n}{k}_r\,k!h_k^{(r-q)}. \label{hhi}
\end{align}
\end{prpstn}

\begin{proof}
In \eqref{RS1}, take $\lambda=\mu=-1$ and
\[
 f(t)=-te^{qt}=-\sum_{k\ge1}kq^{k-1}\frac{t^k}{k!}.
\]
The left-hand side becomes $-(1-t)^{q-r}\log(1-t)$, as in
\eqref{gfHH} with $p=r-q$. Since $\mu^k a_k=(-1)^{k+1}kq^{k-1}$
for $k\ge1$, comparison of the coefficients of $t^n$ gives
\eqref{hhf}. Multiplying by $(-1)^{n+1}$ yields
\begin{equation}\label{signedhh}
 \sum_{k=1}^n (-1)^{n-k}\first{n}{k}_r\,kq^{k-1}=(-1)^{n+1}n!h_n^{(r-q)}.
\end{equation}
With both sequences set to zero at index $0$, \eqref{hhi} follows
by applying \eqref{inv} to \eqref{signedhh} or, equivalently,
\eqref{uinv} to \eqref{hhf}.
\end{proof}

For nonnegative integer orders, \eqref{hhf} is the formula of Can and
Da\u{g}l{\i}~\cite[\S5.3, p.~129]{CD} with their parameter $p$ set to
$-q$. Karg{\i}n and Can~\cite[p.~543, following Eq.~(27)]{KC} give the
inverse. For fixed $n$ and $r$, both sides of each identity are
polynomials in $q$ by \eqref{dh}. Their values at the nonnegative
integer orders determine them for all complex orders, including the
negative orders used in Theorem~\ref{thm:tail}. For infinite series
involving harmonic and hyperharmonic numbers, see Chen~\cite{XChen} and
Chen, Wang and Zhang~\cite{CWZ}.

The $r$-Lah transform of the monomial derivatives in
Proposition~\ref{prop:hh} involves generalized Laguerre polynomials. We
use the finite expansion~\cite[Eq.~18.5.12]{DLMF}
\[
 L_n^{(\alpha)}(x)=
 \sum_{k=0}^n\binom{n+\alpha}{n-k}\frac{(-x)^k}{k!},
 \qquad L_n(x)=L_n^{(0)}(x).
\]
The finite sum is polynomial in $\alpha$, so the Laguerre identities
used below extend to the negative integer parameters in \eqref{lah-row},
\eqref{diag-laguerre} and \eqref{jac-weighted}.

\begin{prpstn}\label{prop:lah-monomials}
For $n\ge1$, $r\in\Nzero$ and $q\in\C$,
\begin{align}
 n!L_{n-1}^{(2r)}(q)
   &=\sum_{k=1}^n(-1)^{k+1}\lah{n}{k}_r\,kq^{k-1},
     \label{lah-monomials}\\
 nq^{n-1}
   &=\sum_{k=1}^n(-1)^{k+1}\lah{n}{k}_r\,k!L_{k-1}^{(2r)}(q).
     \label{lah-monomials-inv}
\end{align}
\end{prpstn}

\begin{proof}
In \eqref{RL}, take $f(t)=-te^{qt}$, $\lambda=1$ and $\mu=-1$.
The Laguerre generating function~\cite[Eq.~18.12.13]{DLMF} gives
\[
 \begin{aligned}
 \frac{1}{(1-t)^{2r}}f\!\left(-\frac{t}{1-t}\right)
 &=\frac{t}{(1-t)^{2r+1}}\exp\!\left(-\frac{qt}{1-t}\right)\\
 &=\sum_{n\ge1}L_{n-1}^{(2r)}(q)t^n.
 \end{aligned}
\]
Comparing coefficients of $t^n$ yields \eqref{lah-monomials}.
With both zeroth terms set to zero, applying \eqref{lah-inv} and
multiplying by $(-1)^{n+1}$ gives \eqref{lah-monomials-inv}.
\end{proof}

This is Barry's associated Laguerre transform with parameter
$2r-1$~\cite[\S5]{Ba}. In our normalization the $r$-Lah polynomial
of Deb et al.~\cite[p.~6, following Eq.~(1.14)]{DDPS} is
\begin{equation}\label{lah-row}
 \sum_{k=0}^n \lah{n}{k}_r x^k=n!L_n^{(2r-1)}(-x).
\end{equation}
Differentiating at $x=-q$ gives \eqref{lah-monomials}
by the Laguerre derivative formula~\cite[Eq.~18.9.23]{DLMF}.
Conversely, \eqref{lah-monomials-inv} is the expansion of
$q^{n-1}$~\cite[Eq.~18.18.19]{DLMF} multiplied by $n$ and
written in terms of $r$-Lah numbers using \eqref{lah-explicit}.

\begin{crllr}[A common evaluation of two transforms]\label{cor:01}
For $n\ge1$, $r\in\Nzero$ and $p\in\C$,
\begin{equation}\label{common-inverse}
 \begin{aligned}
 \sum_{k=1}^n(-1)^{k+1}\second{n}{k}_r\,k!h_k^{(p)}
 &=\sum_{k=1}^n(-1)^{k+1}\lah{n}{k}_r\,k!L_{k-1}^{(2r)}(r-p)\\
 &=n(r-p)^{n-1}.
 \end{aligned}
\end{equation}
In particular, at order zero we have
\begin{align*}
 (n-1)!&=\sum_{k=1}^n(-1)^{k+1}\first{n}{k}_r\,kr^{k-1},\\
 nr^{n-1}&=\sum_{k=1}^n(-1)^{k+1}\second{n}{k}_r(k-1)!\\
 &=\sum_{k=1}^n(-1)^{k+1}\lah{n}{k}_r\,k!L_{k-1}^{(2r)}(r).
\end{align*}
At order one we have
\begin{align*}
 n!H_n&=\sum_{k=1}^n(-1)^{k+1}\first{n}{k}_r\,k(r-1)^{k-1},\\
 n(r-1)^{n-1}&=\sum_{k=1}^n(-1)^{k+1}\second{n}{k}_r\,k!H_k\\
 &=\sum_{k=1}^n(-1)^{k+1}\lah{n}{k}_r\,k!L_{k-1}^{(2r)}(r-1).
\end{align*}
\end{crllr}

\begin{proof}
Set $q=r-p$ in \eqref{hhi} and \eqref{lah-monomials-inv} to obtain
\eqref{common-inverse}. The special cases follow from \eqref{hhf}
and \eqref{common-inverse} using $h_k^{(0)}=1/k$ and $h_k^{(1)}=H_k$.
\end{proof}

\begin{rmrk}[A shift of the Laguerre argument]\label{rem:lah-shift}
The two Laguerre values in Corollary~\ref{cor:01} are related by
the row sums of the classical Lah numbers. For $n\ge1$,
\begin{equation}\label{lag-unit-shift}
 L_{n-1}^{(2r)}(r-1)
 =\sum_{j=0}^{n-1}\frac{L_{n-1-j}^{(2r)}(r)}{j!}
       \sum_{\ell=0}^j\lah{j}{\ell}.
\end{equation}
Indeed, the Laguerre addition formula~\cite[Eq.~18.18.10]{DLMF}
with parameters $2r$ and $-1$ and arguments $r$ and $-1$ gives
$\sum_{j=0}^{n-1}L_{n-1-j}^{(2r)}(r)L_j^{(-1)}(-1)$ for the
left-hand side. By Barry~\cite[Example~4]{Ba},
$j!L_j^{(-1)}(-1)=\sum_{\ell=0}^j\lah{j}{\ell}$.
\end{rmrk}

\begin{rmrk}[Classical transforms, $r=0$]\label{rem:h0}
Equations \eqref{inv} and \eqref{uinv} reduce to the classical
Stirling inversion formulas~\cite{C}. Proposition~\ref{prop:hh}
then gives, for $n\ge1$ and $q\in\C$,
\begin{align*}
 n!h_n^{(-q)}
 &=\sum_{k=1}^n(-1)^{k+1}\first{n}{k}\,kq^{k-1},\\
 nq^{n-1}&=\sum_{k=1}^n(-1)^{k+1}\second{n}{k}\,k!h_k^{(-q)}.
\end{align*}
Taking $q=-p$ with $p$ a positive integer recovers the identities
of Boyadzhiev~\cite{B6}. The cases $q=0$ and $q=-1$ give
\begin{align*}
 \first{n}{1}&=(n-1)!,&
 \sum_{k=1}^n(-1)^{k+1}\second{n}{k}(k-1)!&=\delta_{n,1},\\
 \sum_{k=1}^n \first{n}{k}\,k&=n!H_n,&
 \sum_{k=1}^n(-1)^{k+1}\second{n}{k}\,k!H_k&=(-1)^{n-1}n,
\end{align*}
where $\delta_{n,1}$ is the Kronecker delta.
\end{rmrk}

\subsection{Negative orders and factorial sums}

Fix $m\in\Nzero$. Taking $q=r+m$ gives order $-m$. The factor $y-m$
occurs in $\fall{y}{k}$ exactly when $k>m$, which accounts for the two
cases below. Set $D_{0,m}=0$ and, for $k\ge1$, write
\begin{equation}\label{D}
 D_{k,m}=\left.\frac{d}{dy}\fall{y}{k}\right|_{y=m}=
 \begin{cases}
  \fall{m}{k}(H_m-H_{m-k}),&1\le k\le m,\\
  (-1)^{k-m-1}m!(k-m-1)!,&k>m.
 \end{cases}
\end{equation}

\begin{thrm}\label{thm:tail}
For $m\in\Nzero$ and $n\ge1$,
\begin{align}
 \sum_{k=1}^n (-1)^{n-k}\first{n}{k}_r\,k(r+m)^{k-1}
   &=D_{n,m},\label{dmforward}\\
 \sum_{k=1}^n \second{n}{k}_r D_{k,m}
   &=n(r+m)^{n-1}.\label{dminverse}
\end{align}
In particular, for $n>m$,
\begin{equation}\label{tail}
 \begin{aligned}
 &m!\sum_{k=m+1}^n(-1)^{k-m-1}\second{n}{k}_r(k-m-1)!\\
 &\qquad=n(r+m)^{n-1}
  -\sum_{k=1}^m \second{n}{k}_r\fall{m}{k}(H_m-H_{m-k}).
 \end{aligned}
\end{equation}
For fixed $r,m$, write $m!T_n$ for the left-hand side of
\eqref{tail} and set $T_n=0$ for $0\le n\le m$. Then, for $n>m$,
\[
 T_n=\sum_{j=m}^{n-1}\second{j}{m}_r(r+m)^{n-1-j}.
\]
Among the partitions counted by $\second{n}{m+1}_r$, exactly $T_n$
have a singleton last block when the blocks are ordered by their
least elements.
\end{thrm}

\begin{proof}
By \eqref{dh} and $\fall{y}{k}=(-1)^k\rise{(-y)}{k}$,
\[
 D_{k,m}=(-1)^{k+1}k!h_k^{(-m)}.
\]
For $1\le k\le m$ the logarithmic derivative of $\fall{y}{k}$
at $m$ is $H_m-H_{m-k}$. For $k>m$ use \eqref{negative-tail}
(cf.~Poon~\cite[Eq.~(12)]{Poon}). This proves \eqref{D}.
Equations \eqref{signedhh} and \eqref{hhi} now yield \eqref{dmforward}
and \eqref{dminverse}. One can also differentiate \eqref{basis} at $y=m$
and its inverse
\[
 \fall{(x-r)}{n}=\sum_{k=0}^n(-1)^{n-k}\first{n}{k}_r x^k
\]
at $x=r+m$ to obtain the same pair. Splitting \eqref{dminverse} at
$k=m$ gives \eqref{tail}.

To remove the signs, put $w_k=(-1)^{k-m-1}(k-m-1)!$ for $k>m$.
By Broder's recurrence~\cite[Theorem~2]{Br}, for $n\ge m$,
\begin{align*}
 T_{n+1}
 &=\second{n}{m}_r+\sum_{k=m+1}^n
       \bigl((r+k)w_k+w_{k+1}\bigr)\second{n}{k}_r\\
 &=(r+m)T_n+\second{n}{m}_r,
\end{align*}
since $w_{m+1}=1$ and $w_{k+1}=-(k-m)w_k$. Iteration gives the stated
sum for $T_n$.

If the last block is the singleton $\{r+j+1\}$, the preceding $r+j$
elements must form $r+m$ blocks. There are $\second{j}{m}_r$ choices
for these blocks. Each of the remaining $n-1-j$ elements can join any
one of them. Summing over $j$ proves the interpretation.
\end{proof}

\begin{rmrk}[The size of the last block]\label{rem:last}
Set $F_n(z)=0$ for $0\le n\le m$. For $n>m$, let $\pi$ range over
the partitions counted by $\second{n}{m+1}_r$, and write $B(\pi)$
for the last block. Then
\begin{align*}
 F_n(z)&=\sum_\pi z^{|B(\pi)|}
       =\sum_{k=m+1}^n\second{n}{k}_r\fall{z}{k-m}\\
       &=z\sum_{j=m}^{n-1}\second{j}{m}_r(r+m+z)^{n-1-j}.
\end{align*}
For a positive integer $z$, color the elements of $B(\pi)$ with
$z$ available colors. If $k-m$ colors occur, splitting $B(\pi)$ into
its color classes gives a partition into $r+k$ blocks. The classes
are the last $k-m$ blocks, since each of their minima exceeds every
earlier block minimum. Conversely, assign distinct colors to the last
$k-m$ blocks in $\fall{z}{k-m}$ ways and merge them. This proves the
first expansion for all positive integers $z$, hence as a polynomial
identity.

For the second expansion, let $r+j+1$ be the minimum of $B(\pi)$.
It contributes $z$, and each later element contributes $r+m+z$,
according as it joins one of the earlier blocks or the last block.
Separating the case in which the last block is a new singleton gives
\[
 F_{n+1}(z)=(r+m+z)F_n(z)+z\second{n}{m}_r.
\]
The two expansions give $F_n'(0)=T_n$, since
$[z]\fall{z}{k-m}=(-1)^{k-m-1}(k-m-1)!$. More generally, for
$1\le s\le n-m$,
\[
 [z^s]F_n(z)=\sum_{j=m}^{n-s}\binom{n-1-j}{s-1}
       \second{j}{m}_r(r+m)^{n-j-s}.
\]
For example, with $r=1$ and $m=2$ we have
$F_4(z)=10z+z(z-1)=9z+z^2$. Nine partitions have a singleton last
block and one has a last block of size two.

At $r=0$, Bower and Deutsch~\cite{OEIS108458} fix the label of the
singleton last block and sum over the number of blocks. Here we fix
the number of blocks and sum over the labels.
\end{rmrk}

\subsection{Negative orders and \texorpdfstring{$r$}{r}-Lah transforms}

For the $r$-Lah analogue of \eqref{dminverse}, replace $\second{n}{k}_r$
by $\lah{n}{k}_r$ and order the lists by increasing minima. The last
list may have any size, provided its least element comes first.

\begin{thrm}\label{thm:lah-tail}
Let $r,m\in\Nzero$. For $n\ge1$, the quantities in \eqref{D} satisfy
\begin{align}
 \sum_{k=1}^n\lah{n}{k}_r D_{k,m}
   &=n!h_n^{(2r+m)},\label{lah-dm}\\
 \sum_{k=1}^n(-1)^{n-k}\lah{n}{k}_r\,k!h_k^{(2r+m)}
   &=D_{n,m}.\label{lah-dm-inv}
\end{align}
Set $U_n=0$ for $0\le n\le m$ and, for $n>m$, let
\[
 U_n=\sum_{k=m+1}^n(-1)^{k-m-1}\lah{n}{k}_r(k-m-1)!.
\]
Then
\begin{align}
 m!U_n&=n!h_n^{(2r+m)}
  -\sum_{k=1}^m\lah{n}{k}_r\fall{m}{k}(H_m-H_{m-k}),\label{lah-split}\\
 U_n&=\sum_{j=m}^{n-1}\lah{j}{m}_r
       \rise{(j+2r+m+1)}{n-j-1}.\label{lah-positive}
\end{align}
Among the partitions into lists counted by $\lah{n}{m+1}_r$,
exactly $U_n$ have the least element of the last list in its first
position.
\end{thrm}

\begin{proof}
Differentiate \eqref{lah-basis} at $x=m$ and use \eqref{dh}
and \eqref{D} to obtain \eqref{lah-dm}. Applying \eqref{lah-inv}
gives \eqref{lah-dm-inv}, and splitting the sum at $k=m$ gives
\eqref{lah-split}.

With $w_k=(-1)^{k-m-1}(k-m-1)!$ for $k>m$, the recurrence of
Nyul and R\'acz~\cite[Theorem~3.1]{NR} gives, for $n\ge m$,
\begin{align*}
 U_{n+1}
 &=\lah{n}{m}_r+\sum_{k=m+1}^n
    \bigl((n+k+2r)w_k+w_{k+1}\bigr)\lah{n}{k}_r\\
 &=\lah{n}{m}_r+(n+2r+m)U_n,
\end{align*}
since $w_{m+1}=1$ and $w_{k+1}=-(k-m)w_k$. Iteration yields
\eqref{lah-positive}.

The same recurrence counts the stated partitions. The new largest
element $n+r+1$ can form a singleton last list in $\lah{n}{m}_r$
ways. Otherwise, it must be inserted into one of the $r+m+1$
existing lists. Of the $n+2r+m+1$ positions, only the one at the
front of the last list is forbidden. Removing the largest element
reverses the construction, and the initial count at $n=m$ is zero.
\end{proof}

\begin{crllr}\label{cor:lah-tail}
For $n>m$, the two sums in Theorems~\ref{thm:tail}
and~\ref{thm:lah-tail} are related by
\begin{equation}\label{lah-tail-link}
 U_n=\sum_{j=m+1}^n\first{n}{j}_r T_j.
\end{equation}
\end{crllr}

\begin{proof}
Substitute \eqref{prod} into the definition of $U_n$ and interchange
the sums. The inner sum is
$\sum_{k=m+1}^j(-1)^{k-m-1}\second{j}{k}_r(k-m-1)!=T_j$ by \eqref{tail}.
\end{proof}

\begin{rmrk}[Records in the last list]\label{rem:lah-records}
A record low (left-to-right minimum) is an entry smaller than every
preceding entry of its list. The first entry always counts. Set
$G_n(z)=0$ for $0\le n\le m$. For $n>m$, let $\pi$ range over the
partitions counted by $\lah{n}{m+1}_r$. Let $B(\pi)$ be its last list
and let $\operatorname{rec}(B(\pi))$ count its record lows. Then
\[
 G_n(z)=\sum_\pi z^{\operatorname{rec}(B(\pi))}
       =\sum_{k=m+1}^n\lah{n}{k}_r\fall{z}{k-m}.
\]
Indeed, both expressions vanish at $n=m$ and satisfy
\[
 G_{n+1}(z)=(n+2r+m+z)G_n(z)+z\lah{n}{m}_r.
\]
For the first sum, inserting the largest element at the front of
the last list adds one record low. The other $n+2r+m$ positions
preserve the count. A new singleton last list contributes $z$.
For the second sum, use the $r$-Lah recurrence and
$\fall{z}{s+1}=(z-s)\fall{z}{s}$.

At $z=1$, iteration gives the vertical recurrence of Nyul and
R\'acz~\cite[Theorem~3.3]{NR} for $G_n(1)=\lah{n}{m+1}_r$.
Their construction allows insertion at the front of the last list
at every step after its creation. For $G_n'(0)=U_n$ this position
is excluded, since the last list has exactly one record low if and
only if it begins with its minimum. For $r=1$ and $m=2$,
$G_4(z)=20z+z(z-1)=19z+z^2$. The only partition with two record
lows in the last list is $\{(1),(2),(3),(5,4)\}$.

Shattuck~\cite{Shattuck} counts record lows over all lists, excluding
the minimum of each list. He also groups partitions by the minimum of
the last list. In $G_n(z)$ only records in that list contribute, and its
minimum counts as a record.

The transform in \eqref{lah-tail-link} extends to the polynomials
$F_j$ of Remark~\ref{rem:last} and $G_n$. For $n>m$, we have
\[
 G_n(z)=\sum_{j=m+1}^n\first{n}{j}_r F_j(z).
\]
This follows by inserting the falling factorial expansion of $F_j(z)$
and using \eqref{prod}. Taking the coefficient of $z$ recovers
\eqref{lah-tail-link}.

For a counting proof, we refine the cycle construction of Nyul and
R\'acz~\cite[Corollary~3.1]{NR}, ordering the cycles as in
Shattuck~\cite[proof of (3)]{Shattuck22}. Take a
permutation counted by $\first{n}{j}_r$. Label its $j+r$ cycles by
increasing least element, so the distinguished cycles receive labels
$1,\ldots,r$. Partition the labels into $m+1+r$ blocks with the
first $r$ labels in distinct blocks. Within each block, write each
cycle with its least element first, order the cycles by decreasing
label and concatenate them into a list.

The first entries of the cycles are precisely the record lows of
that list. Cutting immediately before each record low recovers the
cycles and hence the partition of their labels. Since the least
label in a block corresponds to the least entry of its list, the
last block gives the last list. A last block of size $s$ therefore
corresponds to a last list with exactly $s$ record lows.
\end{rmrk}

\subsection{Classical sums and the first two negative orders}

At $r=0$, Theorem~\ref{thm:tail} gives finite sums of classical Stirling
numbers for arbitrary order $-m$.

\begin{crllr}[Finite sums at $r=0$]
For $n\ge1$ and $m\in\Nzero$, substituting \eqref{negative} into
Remark~\ref{rem:h0} gives
\begin{align*}
 \sum_{k=1}^n (-1)^{n-k}\first{n}{k}\,km^{k-1}
 &=(-1)^{n+1}n!\sum_{i=0}^{n-1}\binom{m}{i}\frac{(-1)^i}{n-i},\\
 nm^{n-1}
 &=\sum_{k=1}^n(-1)^{k+1}\second{n}{k}\,k!
       \sum_{i=0}^{k-1}\binom{m}{i}\frac{(-1)^i}{k-i}.
\end{align*}
For $n>m$ the first sum is $(-1)^{n-m-1}m!(n-m-1)!$.
In the second sum the contribution from $k>m$ is
$m!\sum_{j=m}^{n-1}\second{j}{m}m^{n-1-j}$.
\end{crllr}

In \eqref{tail}, the correction involves only the term
$k=1$ for $m=1$ and the terms $k=1,2$ for $m=2$.

\begin{crllr}\label{cor:two}
For $n\ge2$,
\begin{align}
 \sum_{k=1}^n (-1)^{n-k}\first{n}{k}_r\,k(r+1)^{k-1}
 &=(-1)^n(n-2)!,\label{m1a}\\
 \sum_{k=2}^n(-1)^k \second{n}{k}_r(k-2)!
 &=n(r+1)^{n-1}-\second{n}{1}_r.\label{m1b}
\end{align}
For $n\ge3$,
\begin{align}
 \frac12\sum_{k=1}^n (-1)^{n-k}\first{n}{k}_r\,k(r+2)^{k-1}
 &=(-1)^{n+1}(n-3)!,\label{m2a}\\
 \sum_{k=3}^n(-1)^{k+1}\second{n}{k}_r(k-3)!
 &=\tfrac12\left(n(r+2)^{n-1}-\second{n}{1}_r-3\second{n}{2}_r\right).
 \label{m2b}
\end{align}
\end{crllr}

\begin{proof}
Apply Theorem~\ref{thm:tail} with $m=1,2$. The initial values are
$D_{1,1}=D_{1,2}=1$ and $D_{2,2}=-2h_2^{(-2)}=3$. Divide by $2!$ when
$m=2$. By \eqref{fd},
\[
 \second{n}{1}_r=(r+1)^n-r^n,\qquad
 \second{n}{2}_r=\tfrac12\big((r+2)^n-2(r+1)^n+r^n\big).
 \qedhere
\]
\end{proof}

\begin{crllr}[Classical factorial sums, $r=0$]\label{cor:two0}
For $n\ge2$,
\begin{align*}
 \sum_{k=1}^n (-1)^{n-k}\first{n}{k}\,k&=(-1)^n(n-2)!,&
 \sum_{k=2}^n(-1)^k \second{n}{k}(k-2)!&=n-1.
\end{align*}
For $n\ge3$,
\begin{align*}
 \sum_{k=1}^n (-1)^{n-k}\first{n}{k}\,k2^{k-2}&=(-1)^{n+1}(n-3)!,\\
 \sum_{k=3}^n(-1)^{k+1}\second{n}{k}(k-3)!&=2^{n-2}(n-3)+1.
\end{align*}
\end{crllr}

\begin{proof}
Set $r=0$ in Corollary~\ref{cor:two} and use $\second{n}{1}=1$ and
$\second{n}{2}=2^{n-1}-1$.
\end{proof}

\section{Cauchy polynomials and their transforms}\label{sec:cauchy}

\subsection{Stirling and Lah transforms of Cauchy polynomials}

We adopt the convention of Komatsu and Mez\H{o}~\cite{KM} and
Cereceda~\cite{CeC} for the Cauchy polynomials of the second kind,
\begin{equation}\label{cauchydef}
 \sum_{n\ge0}\hc_n(x)\frac{t^n}{n!}
    =\frac{t(1+t)^{x-1}}{\log(1+t)},\qquad
 \hc_n=\hc_n(0).
\end{equation}
Thus $\hc_1(x)=x-\tfrac12$. Integrating $(1+t)^{x-u}$ over $0\le u\le1$
gives \eqref{cauchydef}. We use the resulting
integral~\cite[Eq.~(3)]{CeC} alongside the corresponding power moment
\[
 \hc_k(x)=\int_0^1\fall{(x-u)}{k}\,du,\qquad
 M_n(z)=\int_0^1(z-u)^n\,du=\frac{z^{n+1}-(z-1)^{n+1}}{n+1}.
\]

\begin{prpstn}\label{prop:cauchy}
For $n\ge0$ and $x\in\C$,
\begin{align}
 \sum_{k=0}^n \second{n}{k}_r\hc_k(x)&=M_n(r+x), \label{cauchy-p}\\
 \hc_n(x)&=\sum_{k=0}^n (-1)^{n-k}\first{n}{k}_r M_k(r+x). \label{cauchy-p-inv}
\end{align}
In particular, the Cauchy numbers of the second kind satisfy
\begin{align}
 \sum_{k=0}^n \second{n}{k}_r\hc_k
 &=\frac{r^{n+1}-(r-1)^{n+1}}{n+1},\label{cauchy}\\
 \hc_n&=\sum_{k=0}^n(-1)^{n-k}\first{n}{k}_r
      \frac{r^{k+1}-(r-1)^{k+1}}{k+1}.\label{cauchy-inv}
\end{align}
\end{prpstn}

\begin{proof}
Substitute $y=x-u$ in \eqref{basis} and integrate over $[0,1]$.
This gives \eqref{cauchy-p} and explains the dependence on $r+x$.
Equivalently, \eqref{RS11} with $\lambda=\mu=1$ gives
\begin{equation}\label{c2}
 \sum_{n\ge0}\left(\sum_{k=0}^n \second{n}{k}_r\hc_k(x)\right)\frac{t^n}{n!}
   =e^{(r+x-1)t}\frac{e^t-1}{t}
   =\frac{e^{(r+x)t}-e^{(r+x-1)t}}{t}.
\end{equation}
The coefficient of $t^n/n!$ is $M_n(r+x)$. Apply \eqref{inv} to
obtain \eqref{cauchy-p-inv}, then set $x=0$ in both identities.
\end{proof}

Cereceda~\cite[Eq.~(15)]{CeC} expands $\hc_n(x)$ using first-kind
Stirling numbers with parameter $-x$. In \eqref{cauchy-p-inv} the
parameter $r$ is independent of $x$. Only the moments $M_k(r+x)$ depend
on $x$.

\begin{crllr}[Classical Cauchy identities, $r=0$]\label{cor:cauchy0}
At $r=0$, Proposition~\ref{prop:cauchy} gives
\[
 \sum_{k=0}^n\second{n}{k}\hc_k(x)=M_n(x),\qquad
 \hc_n(x)=\sum_{k=0}^n(-1)^{n-k}\first{n}{k}M_k(x).
\]
At $x=0$ we recover the pair in Cereceda~\cite[\S2.1, Eq.~(12) and
the identity following Eq.~(18)]{CeC},
\[
 \sum_{k=0}^n \second{n}{k}\hc_k=\frac{(-1)^n}{n+1},
 \qquad
 \hc_n=(-1)^n\sum_{k=0}^n\first{n}{k}\frac{1}{k+1}.
\]
\end{crllr}

\begin{rmrk}[Two specializations]
At $r=1$ and $x=0$, the distinguished element imposes no restriction.
Thus \eqref{cauchy} and \eqref{cauchy-inv} become
\[
 \sum_{k=0}^n \second{n+1}{k+1}\hc_k=\frac1{n+1},\qquad
 \hc_n=\sum_{k=0}^n(-1)^{n-k}\first{n+1}{k+1}\frac{1}{k+1}.
\]
The second formula is Cereceda's Eq.~(17)~\cite{CeC}.

At $x=-r$ the moment reduces to $M_n(0)=(-1)^n/(n+1)$, giving
\[
 \sum_{k=0}^n \second{n}{k}_r\hc_k(-r)=\frac{(-1)^n}{n+1},\qquad
 \hc_n(-r)=(-1)^n\sum_{k=0}^n\first{n}{k}_r\frac{1}{k+1}.
\]
These are Cereceda's Eqs.~(18) and~(12)~\cite{CeC}, respectively,
and agree with Komatsu and Mez\H{o}~\cite[Theorems~3 and~2]{KM}
for integral $r$. Shiha's $r$-Whitney formulas~\cite[Eqs.~(2.9)
and~(2.4)]{Shiha} give the same pair at $q=1$.
\end{rmrk}

At order one, Komatsu~\cite[Eq.~(15) and Theorem~6]{Komatsu} pairs
$\second{n}{k}_r$ in row $n+r$ with $\hc_{k+r}(x)$ for $r\ge1$ and real
$x$. In \eqref{cauchy-p} the polynomial has index $k$. For degenerate
$r$-Stirling numbers see Chen et al.~\cite{CMKKH}.

The $r$-Lah transform replaces the power in the moment integral by a
rising factorial. To express the result in terms of Cauchy polynomials
of the first kind, we use Cereceda's convention~\cite[Eq.~(3)]{CeC},
\[
 c_n(x)=\int_0^1\fall{(u-x)}{n}\,du=\hc_n(1-x),\qquad c_n=c_n(0),
\]
where the second equality follows by replacing $u$ with $1-u$.

\begin{prpstn}\label{prop:cauchy-lah}
For $n,r\in\Nzero$ and $x\in\C$,
\begin{align}
 \sum_{k=0}^n\lah{n}{k}_r\hc_k(x)
   &=(-1)^n c_n(x+2r),\label{cauchy-lah}\\
 \hc_n(x)&=(-1)^n\sum_{k=0}^n\lah{n}{k}_r c_k(x+2r).
   \label{cauchy-lah-inv}
\end{align}
Equivalently, \eqref{cauchy-lah} gives the reflection formula
\begin{equation}\label{cauchy-reflection}
 \sum_{k=0}^n\lah{n}{k}_r\hc_k(x)=(-1)^n\hc_n(1-2r-x).
\end{equation}
\end{prpstn}

\begin{proof}
Substituting $x-u$ for $x$ in \eqref{lah-basis} and integrating gives
\begin{align*}
 \sum_{k=0}^n\lah{n}{k}_r\hc_k(x)
 &=\int_0^1\rise{(x+2r-u)}{n}\,du\\
 &=(-1)^n\int_0^1\fall{(u-x-2r)}{n}\,du
 =(-1)^n c_n(x+2r).
\end{align*}
Applying the inversion formula \eqref{lah-inv} to this identity
gives \eqref{cauchy-lah-inv}, since $(-1)^{n-k}(-1)^k=(-1)^n$.
Replacing $c_n(x+2r)$ by $\hc_n(1-2r-x)$ yields
\eqref{cauchy-reflection}.
\end{proof}

\begin{crllr}[Cauchy numbers and $r$-Lah numbers]\label{cor:cauchy-lah}
For $n,r\in\Nzero$,
\begin{align}
 \sum_{k=0}^n\lah{n}{k}_r\hc_k
   &=(-1)^n c_n(2r),\label{cauchy-lah-num}\\
 \hc_n&=(-1)^n\sum_{k=0}^n\lah{n}{k}_r c_k(2r).
   \label{cauchy-lah-num-inv}
\end{align}
At $r=0$ we recover the classical pair~\cite[Remark~3]{CeC}
\[
 \sum_{k=0}^n\lah{n}{k}\hc_k=(-1)^n c_n,\qquad
 \sum_{k=0}^n\lah{n}{k}c_k=(-1)^n\hc_n.
\]
\end{crllr}

\begin{proof}
Set $x=0$ in \eqref{cauchy-lah} and \eqref{cauchy-lah-inv}.
Then take $r=0$ and multiply the second identity by $(-1)^n$.
\end{proof}

By \eqref{lah-explicit}, \eqref{cauchy-lah-num} is Cereceda's
formula~\cite[Theorem~2, Eq.~(29)]{CeC} at $2r$. For general $x$,
insert the expansion of $\hc_k(x)$ in~\cite[Eq.~(35)]{CeC}
into \eqref{cauchy-lah}. Vandermonde's identity
\[
 \sum_{k=j}^n\binom{n+2r-1}{n-k}\binom{x}{k-j}
   =\binom{n+x+2r-1}{n-j}
\]
then yields $(-1)^n c_n(x+2r)$ by the same Eq.~(29).
The $r$-Lah formulation also gives the inverse.

\begin{rmrk}[Composition of the two $r$-Stirling transforms]
\label{rem:cauchy-composition}
Applying the unsigned first-kind $r$-Stirling transform to the
moments in \eqref{cauchy-p} gives
\begin{equation}\label{cauchy-composition}
 \begin{aligned}
 \sum_{j=0}^n\first{n}{j}_r M_j(r+x)
  &=\sum_{k=0}^n\lah{n}{k}_r\hc_k(x)\\
  &=(-1)^n c_n(x+2r).
 \end{aligned}
\end{equation}
Substitute \eqref{cauchy-p} into the first sum and interchange the
sums. By \eqref{prod}, the coefficient of $\hc_k(x)$ is
$\lah{n}{k}_r$. The last equality is \eqref{cauchy-lah}.
\end{rmrk}

\begin{rmrk}[The fixed point of the reflection]\label{rem:cauchy-fixed}
The map $x\mapsto1-2r-x$ in \eqref{cauchy-reflection} is an
involution. At its fixed point $x=\tfrac12-r$ we have
\begin{equation}\label{cauchy-fixed}
 \sum_{k=0}^n\lah{n}{k}_r\hc_k\left(\tfrac12-r\right)
   =(-1)^n\hc_n\left(\tfrac12-r\right).
\end{equation}
\end{rmrk}

\subsection{Binomial evaluations and weighted transforms}

Expanding $M_n(r)=\int_0^1(r-1+u)^n\,du$ about the left endpoint gives
\begin{equation}\label{binom-M}
 \sum_{k=0}^n \second{n}{k}_r\hc_k
   =\sum_{k=0}^n\binom nk\frac{(r-1)^{n-k}}{k+1}
   =\sum_{k=0}^n\binom nk\frac{(r-1)^k}{n-k+1}.
\end{equation}
Melzak's interpolation formula~\cite{Mel,B5} allows us to replace the
denominator $k+1$ by $k+y$. For $x\in\C$, $P\in\C[z]$ of degree at most
$n$ and $y\in\C\setminus\{0,-1,\ldots,-n\}$, it states that
\begin{equation}\label{melzak}
 \sum_{k=0}^n(-1)^k\binom nk\frac{P(x-k)}{k+y}
    =\frac{n!P(x+y)}{\rise{y}{n+1}}.
\end{equation}
Indeed, after multiplication by $\rise{y}{n+1}$, both sides are
polynomials in $y$ of degree at most $n$. At $y=-i$ for $0\le i\le n$, only the
$k=i$ term survives on the left, with value
$(-1)^i\binom ni(-1)^i i!(n-i)!\,P(x-i)=n!P(x-i)$.
Agreement at these $n+1$ nodes proves the polynomial identity.
To apply it to \eqref{binom-M}, take
\[
 P(z)=\sum_{j=0}^n\binom{-z}{j}(r-1)^{n-j}(-r)^j.
\]
By the binomial theorem, $P(-k)=(-1)^k(r-1)^{n-k}$ for $0\le k\le n$.
Hence \eqref{melzak} with $x=0$ and $y=1$ gives the first binomial
sum in \eqref{binom-M} as
\[
 \frac{P(1)}{n+1}
 =\frac{1}{n+1}\sum_{j=0}^n r^j(r-1)^{n-j}
 =\frac{r^{n+1}-(r-1)^{n+1}}{n+1}.
\]

\begin{rmrk}[Binomial sums for the $r$-Lah transform]\label{rem:lah-binom}
For $n,r\in\Nzero$, the integral in the proof of
Proposition~\ref{prop:cauchy-lah} gives two binomial expansions,
\begin{equation}\label{lah-cauchy-binom}
 \begin{aligned}
 \sum_{k=0}^n\lah{n}{k}_r\hc_k
 &=\sum_{k=0}^n(-1)^k\binom nk\rise{(2r-1)}{n-k}\hc_k\\
 &=\sum_{k=0}^n(-1)^k\binom nk\rise{(2r)}{n-k}c_k\\
 &=(-1)^n c_n(2r).
 \end{aligned}
\end{equation}
Indeed, apply the binomial theorem for rising factorials to
$\rise{(2r-u)}{n}$, using $2r-u=(2r-1)+(1-u)$ for the first
expansion and $2r-u=2r+(-u)$ for the second. The integrals are
\[
 \int_0^1\rise{(1-u)}{k}\,du=(-1)^k\hc_k,\qquad
 \int_0^1\rise{(-u)}{k}\,du=(-1)^k c_k.
\]
The last equality in \eqref{lah-cauchy-binom} follows from
\eqref{cauchy-lah-num}.

The sum involving $c_k$ is Chen and Guo's formula~\cite[Proposition~20,
Eq.~(10)]{ChenGuo} at $\alpha=2r$, with their $b_k=(-1)^k\hc_k$.
The two expansions also follow from Cereceda's Eqs.~(35) and~(34)
in~\cite{CeC} at $1-2r$ and $2r$, respectively, using
$\hc_n(1-2r)=c_n(2r)$.

Expanding $\rise{(2r-1+u)}{n}$ in ordinary powers before integrating
gives a third expression,
\begin{equation}\label{lah-cauchy-moments}
 \begin{aligned}
 \sum_{k=0}^n\lah{n}{k}_r\hc_k
 &=\sum_{j=0}^n\first{n}{j}
     \sum_{k=0}^j\binom jk\frac{(2r-1)^{j-k}}{k+1}\\
 &=\sum_{j=0}^n\first{n}{j}
     \frac{(2r)^{j+1}-(2r-1)^{j+1}}{j+1}\\
 &=(-1)^n c_n(2r).
 \end{aligned}
\end{equation}
The inner sum is \eqref{binom-M} with $n$ and $r$ replaced by
$j$ and $2r$, so the preceding Melzak evaluation applies.
Equivalently, the convolution of Nyul and R\'acz~\cite[Theorem~3.11]{NR}
with parameters $0$ and $2r$ gives
$\lah{n}{k}_r=\sum_{j=k}^n\first{n}{j}\second{j}{k}_{2r}$.
\end{rmrk}

Keeping $y$ free in Melzak's formula introduces the factor $1/(k+y)$ in
the $r$-Lah sum of Proposition~\ref{prop:cauchy-lah}.

\begin{prpstn}\label{prop:weighted-lah}
For $n,r\in\Nzero$, $x\in\C$ and $y\in\C\setminus\{0,-1,\ldots,-n\}$,
\begin{equation}\label{weighted-lah}
 \begin{aligned}
 &\sum_{k=0}^n\lah{n}{k}_r\frac{\hc_k(x)}{k+y}\\
 &\qquad=\frac{n!}{\rise{y}{n+1}}\sum_{j=0}^n\binom{-y}{j}
       \rise{(2r+j)}{n-j}c_j(x+2r).
 \end{aligned}
\end{equation}
\end{prpstn}

\begin{proof}
For fixed $x$, consider the polynomial of degree at most $n$
\[
 P(z)=\sum_{j=0}^n\binom{-z}{j}\rise{(2r+j)}{n-j}c_j(x+2r).
\]
For $0\le j\le k\le n$, we have
\[
 \binom kj\rise{(2r+j)}{n-j}
 =\rise{(2r+k)}{n-k}\lah{k}{j}_r
\]
by \eqref{lah-explicit}. Thus the inverse transform
\eqref{cauchy-lah-inv} gives
\begin{align*}
 P(-k)&=\rise{(2r+k)}{n-k}\sum_{j=0}^k\lah{k}{j}_r c_j(x+2r)\\
      &=(-1)^k\rise{(2r+k)}{n-k}\hc_k(x).
\end{align*}
Apply \eqref{melzak} to this polynomial with nodes $-k$ and
evaluation point $y$. Using
$\binom nk\rise{(2r+k)}{n-k}=\lah{n}{k}_r$, we obtain
\[
 \sum_{k=0}^n\lah{n}{k}_r\frac{\hc_k(x)}{k+y}
 =\frac{n!P(y)}{\rise{y}{n+1}},
\]
which is \eqref{weighted-lah}.
\end{proof}

\begin{crllr}\label{cor:weighted-lah-one}
For $n,r\in\Nzero$ and $x\in\C$,
\begin{equation}\label{weighted-lah-one}
 \sum_{k=0}^n\lah{n}{k}_r\frac{\hc_k(x)}{k+1}
 =\frac{1}{n+1}\sum_{j=0}^n(-1)^j\rise{(2r+j)}{n-j}c_j(x+2r).
\end{equation}
At $x=0$, the weighted sum $\sum_{k=0}^n\lah{n}{k}_r\hc_k/(k+1)$
is given by the right-hand side of \eqref{weighted-lah-one}
with $c_j(2r)$ in place of $c_j(x+2r)$.
For $r=0$ and $n\ge1$, \eqref{weighted-lah-one} reduces to
\begin{equation}\label{weighted-lah-classical}
 \sum_{k=1}^n\lah{n}{k}\frac{\hc_k(x)}{k+1}
 =\frac{(n-1)!}{n+1}\sum_{j=1}^n\frac{(-1)^j c_j(x)}{(j-1)!}.
\end{equation}
\end{crllr}

\begin{proof}
Set $y=1$ in \eqref{weighted-lah} and use $\binom{-1}{j}=(-1)^j$.
For $r=0$ and $n\ge1$, the terms of index zero vanish and
$\rise{j}{n-j}=(n-1)!/(j-1)!$ for $1\le j\le n$.
\end{proof}

\begin{crllr}\label{cor:weighted-lah-shift}
For $n,r\in\Nzero$ with $r\ge1$ and $x\in\C$,
\begin{equation}\label{weighted-lah-shift}
 \sum_{k=0}^n\lah{n}{k}_r\frac{\hc_k(x)}{k+2r}
 =\frac{(-1)^n}{n+2r}c_n(x+2r+1).
\end{equation}
\end{crllr}

\begin{proof}
At $y=2r$ the product
$\binom{-2r}{j}\rise{(2r+j)}{n-j}$ equals
$(-1)^j\rise{(2r)}{n}/j!$. Hence the right-hand side of
\eqref{weighted-lah} becomes
\[
 \frac{n!}{n+2r}\sum_{j=0}^n\frac{(-1)^j}{j!}c_j(x+2r).
\]
Multiplying Cereceda's difference formula~\cite[Eq.~(39)]{CeC},
$c_j(z+1)-c_j(z)=-j c_{j-1}(z+1)$, by $(-1)^j/j!$ and summing
over $1\le j\le n$ gives, since $c_0(z)=1$,
\[
 \sum_{j=0}^n\frac{(-1)^j}{j!}c_j(z)
 =\frac{(-1)^n}{n!}c_n(z+1).
\]
Taking $z=x+2r$ proves \eqref{weighted-lah-shift}.
\end{proof}

\subsection{Hyperharmonic diagonals and \texorpdfstring{$p$}{p}-Cauchy numbers}

Let $p\in\Nzero$. In both moment expansions the integral of $(-u)^k$
with weight $(1-u)^p$ is a hyperharmonic number of index $k+p+1$ and
order $-k$. As $k$ varies, the sum of the index and the order remains
$p+1$.

\begin{recall}[$p$-Cauchy numbers and hyperharmonic diagonals]
For $n,p\in\Nzero$, the integral representations of
Rahmani~\cite[Theorems~2.4 and~3.1]{Rahmani} give the $p$-Cauchy
numbers of the first and second kinds,
\begin{align*}
 c_{n,p}&=(p+1)\int_0^1\fall{u}{n}(1-u)^p\,du,\\
 \hc_{n,p}&=(p+1)\int_0^1\fall{(-u)}{n}(1-u)^p\,du.
\end{align*}
In particular, $c_{n,0}=c_n$ and $\hc_{n,0}=\hc_n$.
For $k,p\in\Nzero$, the beta integral and \eqref{negative-tail}
give
\begin{equation}\label{diag-beta}
 \int_0^1(-u)^k(1-u)^p\,du
 =\frac{(-1)^k k!p!}{(k+p+1)!}
 =h_{k+p+1}^{(-k)}.
\end{equation}
For $k\ge1$ the last equality is the negative-order formula
of Dil and Muniro\u{g}lu~\cite[p.~419, Definition~25 and Remark~26]{DMi}
at index $k+p+1$ and order $-k$. For $k=0$ it follows from
$h_{p+1}^{(0)}=1/(p+1)$.
\end{recall}

\begin{thrm}\label{thm:p-diagonals}
For $n,r,p\in\Nzero$,
\begin{align}
 \sum_{k=0}^n\second{n}{k}_r\hc_{k,p}
 &=(p+1)\sum_{k=0}^n\binom nk r^{n-k}h_{k+p+1}^{(-k)},
 \label{p-diag-stirling}\\
 \sum_{k=0}^n\lah{n}{k}_r\hc_{k,p}
 &=(p+1)\sum_{k=0}^n\first{n}{k}_{2r}h_{k+p+1}^{(-k)}.
 \label{p-diag-lah}
\end{align}
\end{thrm}

\begin{proof}
Substitute the integral for $\hc_{k,p}$ in each sum.
By \eqref{basis} and \eqref{lah-basis}, the left-hand sides become
\begin{align*}
 &(p+1)\int_0^1(r-u)^n(1-u)^p\,du,\\
 &(p+1)\int_0^1\rise{(2r-u)}{n}(1-u)^p\,du,
\end{align*}
respectively. The coefficients of $(-u)^k$ in $(r-u)^n$ and
$\rise{(2r-u)}{n}$ are $\binom nk r^{n-k}$ and, by
\eqref{first-basis}, $\first{n}{k}_{2r}$. Integrating term by term
and using \eqref{diag-beta} proves both identities.
\end{proof}

For $p=0$ we recover the ordinary Cauchy numbers. The diagonal
in both sums follows from \eqref{negative} and \eqref{negative-tail}
with $m=k$ and $n=k+1$,
\[
 h_{k+1}^{(-k)}
    =\sum_{i=0}^k\binom ki\frac{(-1)^{k-i}}{i+1}
    =\frac{(-1)^k}{k+1}.
\]

\begin{crllr}\label{prop:diag}
For $n,r\in\Nzero$,
\begin{align}
 \sum_{k=0}^n \second{n}{k}_r\hc_k
  &=\sum_{k=0}^n\binom nk r^{n-k}h_{k+1}^{(-k)},\label{diag}\\
 \hc_n
  &=\sum_{k=0}^n\sum_{j=0}^k(-1)^{n-k} \first{n}{k}_r
                  \binom kj r^{k-j}h_{j+1}^{(-j)}.\label{diaginv}
\end{align}
\end{crllr}

\begin{proof}
Set $p=0$ in \eqref{p-diag-stirling} and apply \eqref{inv}
to obtain \eqref{diaginv}.
\end{proof}

\begin{rmrk}[Classical diagonal identities, $r=0$]\label{rem:diag-classical}
The diagonal gives the following form of Corollary~\ref{cor:cauchy0}
at $x=0$,
\[
 h_{n+1}^{(-n)}=\sum_{k=0}^n \second{n}{k}\hc_k,\qquad
 \hc_n=\sum_{k=0}^n(-1)^{n-k}\first{n}{k}h_{k+1}^{(-k)}.
\]
\end{rmrk}

The $r$-Lah transform of $\hc_k$ is the unsigned first-kind
$2r$-Stirling transform of the same diagonal as in \eqref{diag}.

\begin{crllr}\label{prop:diag-lah}
For $n,r\in\Nzero$,
\begin{align}
 \sum_{k=0}^n\lah{n}{k}_r\hc_k
 &=\sum_{k=0}^n\first{n}{k}_{2r}h_{k+1}^{(-k)},\label{diag-lah}\\
 \hc_n
 &=\sum_{k=0}^n\sum_{j=0}^k(-1)^{n-k}
   \lah{n}{k}_r\first{k}{j}_{2r}h_{j+1}^{(-j)}.\label{diag-lah-inv}
\end{align}
\end{crllr}

\begin{proof}
Set $p=0$ in \eqref{p-diag-lah}. In this case the second integral
in the proof of Theorem~\ref{thm:p-diagonals} reduces to
\[
 \sum_{k=0}^n\lah{n}{k}_r\hc_k
 =\int_0^1\rise{(2r-u)}{n}\,du
 =\sum_{k=0}^n\first{n}{k}_{2r}\frac{(-1)^k}{k+1}.
\]
Applying \eqref{lah-inv} to \eqref{diag-lah} gives \eqref{diag-lah-inv}.
\end{proof}

Equation \eqref{cauchy-lah-num} evaluates the left-hand side of
\eqref{diag-lah} as $(-1)^n c_n(2r)$. The right-hand side is the
expansion of this value given by Komatsu and
Mez\H{o}~\cite[Theorem~1]{KM}. Cereceda~\cite[Eq.~(11)]{CeC} gives the
expansion for an arbitrary argument.

\begin{rmrk}[Cancellation of the shift]\label{rem:diag-lah}
Interchanging the two sums in \eqref{diag-lah-inv} gives the
coefficient of $h_{j+1}^{(-j)}$ as
\[
 \sum_{k=j}^n(-1)^{n-k}\lah{n}{k}_r\first{k}{j}_{2r}
 =(-1)^{n-j}\first{n}{j}.
\]
This is the second identity of Nyul and
R\'acz~\cite[Theorem~3.11]{NR} with $s=2r$, multiplied by
$(-1)^{n-j}$. Thus \eqref{diag-lah-inv} reduces for every $r$
to the second identity in Remark~\ref{rem:diag-classical}.
The same cancellation occurs in \eqref{diaginv}. Indeed, expanding
$\fall{(y-r)}{n}$ in powers of $y$ and then substituting $y=x+r$
gives
\[
 \sum_{k=j}^n(-1)^{n-k}\first{n}{k}_r\binom{k}{j}r^{k-j}
 =(-1)^{n-j}\first{n}{j}
\]
by comparison with the coefficient of $x^j$ in $\fall{x}{n}$.
Thus the two inverse sums have identical coefficients, independently
of $r$.
Setting $r=0$ in \eqref{diag-lah} and \eqref{cauchy-lah-num} gives
\begin{equation}\label{diag-lah-classical}
 \sum_{k=0}^n\lah{n}{k}\hc_k
 =\sum_{k=0}^n\first{n}{k}h_{k+1}^{(-k)}
 =(-1)^n c_n.
\end{equation}
\end{rmrk}

For arbitrary $p$, expanding $\rise{(2r-u)}{n}$ in rising factorials
of $-u$ relates the two kinds of $p$-Cauchy numbers.

\begin{crllr}\label{cor:p-lah}
For $n,r,p\in\Nzero$,
\begin{equation}\label{p-lah-binom}
 \sum_{k=0}^n\lah{n}{k}_r\hc_{k,p}
 =\sum_{k=0}^n(-1)^k\binom nk\rise{(2r)}{n-k}c_{k,p}.
\end{equation}
\end{crllr}

\begin{proof}
In the proof of \eqref{p-diag-lah}, use
\[
 \rise{(2r-u)}{n}
 =\sum_{k=0}^n\binom nk\rise{(2r)}{n-k}\rise{(-u)}{k}
\]
and $\rise{(-u)}{k}=(-1)^k\fall{u}{k}$. The integral of
$(p+1)\fall{u}{k}(1-u)^p$ is $c_{k,p}$.
\end{proof}

At $r=0$, \eqref{p-lah-binom} gives
\[
 \sum_{k=0}^n\lah{n}{k}\hc_{k,p}=(-1)^n c_{n,p}.
\]
For $n\ge1$ this is the case $q=1$ of Karg{\i}n's identity for
shifted poly-$p$-Cauchy numbers~\cite[Theorem~21, Eq.~(52)]{KarginCauchy}.
At $p=0$ we recover the second binomial sum in \eqref{lah-cauchy-binom}.

The $r$-Lah transform of $h_{k+1}^{(-k)}$ reduces to an integral of a
Laguerre polynomial.

\begin{prpstn}\label{prop:diag-laguerre}
For $n,r\in\Nzero$,
\begin{equation}\label{diag-laguerre}
 \sum_{k=0}^n\lah{n}{k}_r h_{k+1}^{(-k)}
 =n!\left[\binom{n+2r-1}{n+1}-L_{n+1}^{(2r-2)}(1)\right].
\end{equation}
In particular, at $r=1$,
\[
 \sum_{k=0}^n\lah{n}{k}_1 h_{k+1}^{(-k)}
 =n!\bigl(1-L_{n+1}(1)\bigr).
\]
\end{prpstn}

\begin{proof}
Using \eqref{diag-beta} with $p=0$ and the row polynomial
\eqref{lah-row}, we obtain
\begin{align*}
 \sum_{k=0}^n\lah{n}{k}_r h_{k+1}^{(-k)}
 &=\int_0^1\sum_{k=0}^n\lah{n}{k}_r(-u)^k\,du\\
 &=n!\int_0^1 L_n^{(2r-1)}(u)\,du\\
 &=n!\bigl(L_{n+1}^{(2r-2)}(0)-L_{n+1}^{(2r-2)}(1)\bigr).
\end{align*}
The last step uses the Laguerre derivative formula
\cite[Eq.~18.9.23]{DLMF}. The value at zero is
$\binom{n+2r-1}{n+1}$ by the finite expansion
\cite[Eq.~18.5.12]{DLMF}. For $r=1$ this binomial coefficient is
one and $L_{n+1}^{(0)}=L_{n+1}$.
\end{proof}

\section{Lah and Laguerre coefficients}\label{sec:lah}

Multiplying \eqref{gfrl} by $(1-t)^{-1}$ gives the Laguerre coefficients
\begin{equation}\label{lagdef}
 \Lag_r(n,k)=\frac{n!}{k!}\binom{n+2r}{n-k},\qquad
 \Lag(n,k)=\Lag_0(n,k).
\end{equation}
The Laguerre expansion~\cite[Eq.~18.5.12]{DLMF} gives
$n!L_n^{(2r)}(-x)=\sum_{k=0}^n\Lag_r(n,k)x^k$.
In Barry's associated Laguerre transform~\cite[\S5]{Ba}, the choices
$\alpha=2r-1$ and $\alpha=2r$ give the $r$-Lah and Laguerre arrays
\eqref{lah-explicit} and \eqref{lagdef}, respectively.

\begin{prpstn}\label{prop:lag}
For $0\le k\le n$,
\begin{align}
 \Lag_r(n,k)&=\sum_{j=k}^n \first{n}{j}_{r+1}\second{j}{k}_r
             =\sum_{j=k}^n \first{n}{j}_r\second{j}{k}_{r+1},\label{lagprod}\\
 (n+2r)\lah{n}{k}_r&=(k+2r)\Lag_r(n,k).\label{lagrel}
\end{align}
If $f(t)=\sum_{k\ge0}a_k t^k/k!$, then
\begin{equation}\label{lagtrans}
 \sum_{n\ge0}\frac{t^n}{n!}\sum_{k=0}^n\Lag_r(n,k)a_k
   =\frac{1}{(1-t)^{2r+1}}f\!\left(\frac{t}{1-t}\right).
\end{equation}
\end{prpstn}

\begin{proof}
To extend \eqref{prod} to two parameters $a,b\in\Nzero$, apply the
unsigned first-kind transform with parameter $a$ to the $k$th column
of the second-kind array with parameter $b$. By \eqref{gf1rs} and
\eqref{gf2rs}, the resulting column has exponential generating function
$(1-t)^{-a-b}(t/(1-t))^k/k!$. Hence
\[
 \sum_{j=k}^n\first{n}{j}_a\second{j}{k}_b
 =\lah{n}{k}_{(a+b)/2}
 =\frac{n!}{k!}\binom{n+a+b-1}{n-k}.
\]
Here \eqref{lah-explicit} defines the middle expression as a polynomial
in $(a+b)/2$. Nyul and R\'acz~\cite[Theorem~3.11]{NR} give the
convolution for $a,b$ of the same parity, and Iksanov
et al.~\cite[\S6.2, Eq.~(6.5)]{IKMW} extend it to real $a,b$.

Both $(a,b)=(r+1,r)$ and $(r,r+1)$ give
$\lah{n}{k}_{r+1/2}=\Lag_r(n,k)$, proving \eqref{lagprod}. Summing the
columns with weights $a_k$ yields \eqref{lagtrans}. Finally,
$N\binom{N-1}{j}=(N-j)\binom Nj$ with $N=n+2r$ and $j=n-k$ proves
\eqref{lagrel}, including $n=k=r=0$.
\end{proof}

\begin{rmrk}[Laguerre coefficients and Cauchy polynomials]\label{rem:lag-cauchy}
Replacing $\lah{n}{k}_r$ by $\Lag_r(n,k)$ in \eqref{cauchy-lah}
increases the argument of $c_n$ by one. For $n,r\in\Nzero$ and
$x\in\C$,
\begin{equation}\label{lag-cauchy}
 \sum_{k=0}^n\Lag_r(n,k)\hc_k(x)=(-1)^n c_n(x+2r+1).
\end{equation}
For $r\ge1$, multiply \eqref{weighted-lah-shift} by $n+2r$ and
apply \eqref{lagrel}. Both sides of \eqref{lag-cauchy} are polynomials
in $r$, so the identity holds at $r=0$ as well. At $x=0$ it is
Cereceda's Eq.~(29)~\cite{CeC} at $2r+1$. For general $x$ the
translation argument following Corollary~\ref{cor:cauchy-lah}
applies.
\end{rmrk}

The same factor $(1-t)^{-1}$ raises the reflected hyperharmonic order by
one.

\begin{thrm}\label{thm:lahh}
For $d,p\in\C$ and $n\ge1$,
\[
 \sum_{k=1}^n(-1)^{k+1}\binom{n+d-1}{n-k}h_k^{(p)}
 =h_n^{(d-p)}.
\]
Multiplying by $n!$ and taking $d=2r$ and $d=2r+1$ gives, respectively,
\begin{align}
 \sum_{k=1}^n(-1)^{k+1}\lah{n}{k}_r\,k!h_k^{(p)}
   &=n!h_n^{(2r-p)}, \label{lahh}\\
 \sum_{k=1}^n(-1)^{k+1}\Lag_r(n,k)\,k!h_k^{(p)}
   &=n!h_n^{(2r+1-p)}. \label{lagh}
\end{align}
In particular,
\begin{align}
 \sum_{k=1}^n(-1)^{k+1}\lah{n}{k}_r(k-1)!
   &=n!h_n^{(2r)},\label{lahlog}\\
 \sum_{k=0}^n(-1)^{k+1}\Lag_r(n,k)\,k!
   &=-\rise{(2r)}{n}.\label{lagsum}
\end{align}
\end{thrm}

\begin{proof}[Proof by generating functions]
By \eqref{gfHH},
\[
 f_p(t)=\frac{\log(1+t)}{(1+t)^p}
       =\sum_{k\ge1}(-1)^{k+1}k!h_k^{(p)}\frac{t^k}{k!}.
\]
Since $1+t/(1-t)=(1-t)^{-1}$,
\[
 (1-t)^{-d} f_p\!\left(\frac{t}{1-t}\right)
 =-\frac{\log(1-t)}{(1-t)^{d-p}}.
\]
The coefficient of $t^{n-k}$ in $(1-t)^{-d-k}$ is
$\binom{n+d-1}{n-k}$. Comparing coefficients proves the reflection
formula. Equations \eqref{lah-explicit} and \eqref{lagdef} give
\eqref{lahh} and \eqref{lagh}, and $p=0$ in \eqref{lahh} gives
\eqref{lahlog}. For \eqref{lagsum}, take $f(t)=-1/(1+t)$ in
\eqref{lagtrans}. The output is $-(1-t)^{-2r}$.
\end{proof}

\begin{proof}[Second proof of the reflection formula]
By the Chu--Vandermonde identity~\cite[Eq.~15.4.24]{DLMFCV},
\[
 \sum_{k=0}^n\binom{n+d-1}{n-k}\binom{-p}{k}
 =\binom{n+d-p-1}{n}.
\]
By \eqref{dh} (see also Cereceda~\cite[Eqs.~(5) and~(9)]{CeH}),
\[
 \frac{d}{dp}\binom{-p}{k}=(-1)^k h_k^{(p)},\qquad
 \frac{d}{dp}\binom{n+d-p-1}{n}=-h_n^{(d-p)}.
\]
Differentiation followed by a change of sign proves the identity.
\end{proof}

At $d=2r$, multiplying the Chu--Vandermonde identity by $n!$ gives
the Lah connection formula
\[
 \rise{(2r-p)}{n}=\sum_{k=0}^n(-1)^k\lah{n}{k}_r\rise{p}{k}.
\]
This is \eqref{lah-basis} at $x=-p$, or equivalently the formula
of Iksanov et al.~\cite[Eq.~(6.3)]{IKMW} at $x=r-p$. Its derivative
gives \eqref{lahh}, and the shift $r\mapsto r+\tfrac12$ gives
\eqref{lagh}.

At $p=-m$, \eqref{lahh} gives \eqref{lah-dm}, since
$D_{k,m}=(-1)^{k+1}k!h_k^{(-m)}$. The map $p\mapsto 2r-p$ reflects the
order about $r$, whereas $p\mapsto 2r+1-p$ reflects it about
$r+\tfrac12$. This change of one in the reflected order parallels
the shift of the argument in \eqref{cauchy-lah} and \eqref{lag-cauchy}.

At $p=1$, \eqref{lahh} recovers the evaluation of the harmonic
geometric $r$-Lah polynomial at $-1$ by Karg{\i}n and
Can~\cite[p.~542, following Eq.~(25)]{KC}, after a change of sign,
\[
 \sum_{k=1}^n(-1)^{k+1}\lah{n}{k}_r k!H_k=n!h_n^{(2r-1)}.
\]

\begin{crllr}[Classical Lah and Laguerre sums, $r=0$]\label{cor:lah0}
For $n\ge1$, $0\le k\le n$ and $p\in\C$, we have
$\lah{n}{k}=(k/n)\Lag(n,k)$ and
\begin{align*}
 \sum_{k=1}^n(-1)^{k+1}\lah{n}{k}\,k!h_k^{(p)}
 &=n!h_n^{(-p)},\\
 \sum_{k=1}^n(-1)^{k+1}\Lag(n,k)\,k!h_k^{(p)}
 &=n!h_n^{(1-p)}.
\end{align*}
In particular,
\[
 \sum_{k=1}^n(-1)^{k+1}\lah{n}{k}(k-1)!=(n-1)!,
 \qquad
 \sum_{k=0}^n(-1)^{k+1}\Lag(n,k)\,k!=0.
\]
\end{crllr}

The formulas follow by setting $r=0$ in \eqref{lagrel} and
Theorem~\ref{thm:lahh}. In the last sum the term $k=0$ contributes
$-n!$, canceling the sum over $k\ge1$.

\begin{rmrk}[Classical Lah and Laguerre transforms, $r=0$]
The specialization of \eqref{prod} is the classical Lah convolution
$\lah{n}{k}=\sum_{j=k}^n\first{n}{j}\second{j}{k}$.
With $\Lag(n,k)=\binom nk n!/k!$, equations \eqref{lagprod} and
\eqref{lagtrans} specialize to
\begin{align*}
 \Lag(n,k)&=\sum_{j=k}^n \first{n+1}{j+1}\second{j}{k}
           =\sum_{j=k}^n \first{n}{j}\second{j+1}{k+1},\\
 \sum_{n\ge0}\frac{t^n}{n!}\sum_{k=0}^n\Lag(n,k)a_k
  &=\frac{1}{1-t}f\!\left(\frac{t}{1-t}\right).
\end{align*}
The extra factor $(1-t)^{-1}$ in the Laguerre transform raises
the reflected order from $-p$ to $1-p$. The classical Lah sum also
follows from Corollary~\ref{cor:base} with $f(t)=\log(1+t)$ and
$\lambda=\mu=-1$, since
\[
 \log\!\left(1-\frac{t}{1+t}\right)
   =-\log(1+t)
   =\sum_{n\ge1}\frac{t^n}{n!}
      \sum_{k=1}^n(-1)^{n+k-1}\lah{n}{k}(k-1)!.
\]
\end{rmrk}

\section{Binomial, Stirling and Lah transforms of Jacobsthal numbers}\label{sec:jac}

\subsection{Three-column representations and their extensions}

Composing the signed first-kind and second-kind transforms with
parameters $b$ and $a$ leaves a binomial shift. For $a,b\in\Nzero$,
\[
  e^{at}g(e^t-1)=e^{(a-b)t}f(t),\qquad
 g(u)=(1+u)^{-b}f(\log(1+u)).
\]
Comparing the coefficients of the input sequence gives
\begin{equation}\label{shift}
 \sum_{j=k}^n \second{n}{j}_a(-1)^{j-k}\first{j}{k}_b=\binom nk(a-b)^{n-k}.
\end{equation}
In Maier's product formula~\cite[Theorem~4.14(i)]{Maier} this reads
$R(0,1;a)R(1,0;-b)=R(0,0;a-b)$. Taking $a=b$ gives Stirling inversion,
and interchanging $a$ and $b$ reverses the shift.

The Jacobsthal numbers~\cite{BBHM} satisfy $J_0=0$, $J_1=1$ and
$J_{n+2}=J_{n+1}+2J_n$ for $n\ge0$. The characteristic roots $2$
and $-1$ give
\[
 J_n=\frac{2^n-(-1)^n}{3},\qquad
 \sum_{n\ge0}J_n\frac{t^n}{n!}=\frac{e^{2t}-e^{-t}}{3}.
\]
Taking $a-b=r+1$ shifts the roots to $r+3$ and $r$ by the binomial
transformation of Barbero, Cerruti and Murru~\cite[Theorem~4 and the
composition law preceding Proposition~6]{BCM}.

\begin{prpstn}\label{prop:jac}
For $n\ge0$, define $A_n(r)=((r+3)^n-r^n)/3$. Then
\begin{align}
 \sum_{k=0}^n\binom nk(r+1)^{n-k}J_k
   &= A_n(r)=\second{n}{1}_r+2\second{n}{2}_r+2\second{n}{3}_r,\label{jac}\\
 J_n &=\sum_{k=0}^n\binom nk(-r-1)^{n-k}A_k(r).
 \label{jacinv}
\end{align}
\end{prpstn}

\begin{proof}
Multiplying the generating function of $J_n$ by $e^{(r+1)t}$ gives
\[
 \frac{e^{(r+3)t}-e^{rt}}{3}
   =e^{rt}\left((e^t-1)+(e^t-1)^2+\frac{(e^t-1)^3}{3}\right).
\]
The left side generates $A_n(r)$. By \eqref{gf2rs} the right side
gives columns $1,2,3$ with weights $1,2,2$, respectively. Multiplication
by $e^{-(r+1)t}$ gives \eqref{jacinv}.
\end{proof}

The three columns arise from \eqref{basis}. For any integer $u\ge1$,
$\fall{u}{k}=0$ for $k>u$, so
\[
 \frac{(r+u)^n-r^n}{u}
 =\sum_{k=1}^{\min(n,u)}\frac{\fall{u}{k}}{u}\second{n}{k}_r.
\]
Taking $u=3$ gives exactly the three terms in \eqref{jac}.

\begin{crllr}[Classical binomial pair, $r=0$]
Let $a_0=0$ and $a_n=3^{n-1}$ for $n\ge1$. Then
\[
 a_n=\sum_{k=0}^n\binom nk J_k=\second{n}{1}+2\second{n}{2}+2\second{n}{3},\qquad
 J_n=\sum_{k=0}^n(-1)^{n-k}\binom nk a_k.
\]
For $n\ge1$ the binomial sum $\sum_{k=1}^n\binom nk J_k=3^{n-1}$
is the case $k=1$ of Uygun and Erdo\u{g}du~\cite[Theorem~2.2]{UE},
where $k$ denotes their sequence parameter. The inverse sum is
$J_n=\sum_{k=1}^n(-1)^{n-k}\binom nk3^{k-1}$.
\end{crllr}

The weights $1,2,2$ in \eqref{jac} also occur in columns $1,2,3$ of the
$r$-Lah array.

\begin{prpstn}\label{prop:jac-columns}
For $n,r\in\Nzero$, put
\[
 B_n(r)=\frac{\rise{(2r+3)}{n}-\rise{(2r)}{n}}{3}.
\]
Then
\begin{equation}\label{jac-columns}
 \begin{aligned}
 \sum_{k=0}^n\first{n}{k}_{2r+1}J_k
 &=B_n(r)\\
 &=\lah{n}{1}_r+2\lah{n}{2}_r+2\lah{n}{3}_r,
 \end{aligned}
\end{equation}
and conversely,
\begin{equation}\label{jac-columns-inv}
 J_n=\sum_{k=0}^n(-1)^{n-k}\second{n}{k}_{2r+1}B_k(r).
\end{equation}
\end{prpstn}

\begin{proof}
By \eqref{first-basis}, the unsigned first-kind transform with
parameter $2r+1$ sends $x^k$ to $\rise{(x+2r+1)}{n}$.
Applying it to the two powers in $J_k=(2^k-(-1)^k)/3$ gives
$B_n(r)$. Subtract \eqref{lah-basis} at $x=0$ from the same
formula at $x=3$ and divide by three. The weights
$\fall{3}{k}/3$ for $k\ge1$ are $1,2,2$ for $k=1,2,3$ and zero
thereafter. Equation \eqref{uinv} with parameter $2r+1$ gives
\eqref{jac-columns-inv}.
\end{proof}

\begin{rmrk}[From Stirling columns to Lah columns]\label{rem:jac-link}
The sequences in Propositions~\ref{prop:jac} and~\ref{prop:jac-columns}
are related by
\begin{equation}\label{jac-link}
 B_n(r)=\sum_{k=0}^n\first{n}{k}_r A_k(r).
\end{equation}
Indeed, the transform sends $(r+3)^k$ and $r^k$ to
$\rise{(2r+3)}{n}$ and $\rise{(2r)}{n}$, respectively.
Applied to the three columns in \eqref{jac}, the convolution
\eqref{prod} sends each $\second{k}{j}_r$ to $\lah{n}{j}_r$
and preserves the weights $1,2,2$.
\end{rmrk}

\par\penalty-250
\begin{crllr}[Classical Lah numbers, $r=0$]\label{cor:jac-columns}
For $n\ge1$,
\begin{equation}\label{jac-classical-columns}
 \begin{aligned}
 \sum_{k=0}^n\first{n+1}{k+1}J_k
 &=\frac{(n+2)!}{6}\\
 &=\lah{n}{1}+2\lah{n}{2}+2\lah{n}{3},
 \end{aligned}
\end{equation}
and
\begin{equation}\label{jac-classical-inv}
 J_n=\frac16\sum_{k=1}^n(-1)^{n-k}\second{n+1}{k+1}(k+2)!.
\end{equation}
\end{crllr}

\begin{proof}
Set $r=0$ in Proposition~\ref{prop:jac-columns}. We have $B_0(0)=0$
and $B_n(0)=\rise{3}{n}/3=(n+2)!/6$ for $n\ge1$. A single
distinguished element imposes no restriction, so
$\first{n}{k}_1=\first{n+1}{k+1}$ and
$\second{n}{k}_1=\second{n+1}{k+1}$.
\end{proof}

\begin{rmrk}[An arbitrary number of columns]\label{rem:jac-u}
For an integer $u\ge1$, the same two factorial expansions give
\begin{equation}\label{jac-u}
 \begin{aligned}
 \sum_{k=0}^n\first{n}{k}_{2r+1}
    \frac{(u-1)^k-(-1)^k}{u}
 &=\frac{\rise{(2r+u)}{n}-\rise{(2r)}{n}}{u}\\
 &=\sum_{k=1}^{\min(n,u)}
    \frac{\fall{u}{k}}{u}\lah{n}{k}_r.
 \end{aligned}
\end{equation}
For the first equality, use \eqref{first-basis} with parameter $2r+1$ at
$u-1$ and $-1$. For the second, apply the unsigned first-kind
$r$-Stirling transform to the expansion of $((r+u)^n-r^n)/u$ following
Proposition~\ref{prop:jac}. The convolution \eqref{prod} preserves the
coefficients $\fall{u}{k}/u$. Subtracting \eqref{lah-basis} at $0$ from
its value at $u$ gives the same result after division by $u$.

For a counting proof of the second equality, distribute the
$n$ labels $r+1,\ldots,r+n$ among $2r+u$ labeled lists, allowing
empty lists but requiring at least one of the last $u$ lists to
be nonempty. Inserting successive labels gives
$\rise{(2r+u)}{n}-\rise{(2r)}{n}$ such arrangements.
Identify arrangements that differ by a cyclic rotation of the
last $u$ lists. Each orbit has size $u$, since any nontrivial rotation
moves a label in one of these lists to a different list position.

Suppose exactly $k$ of the last $u$ lists are nonempty. Pair the
first $2r$ lists consecutively. For $1\le i\le r$, concatenate the
two lists of pair $i$ with the distinguished element $i$ between
them. Together with the $k$ nonempty lists this gives a partition
counted by $\lah{n}{k}_r$. Conversely, split each distinguished
list at its distinguished element and assign the other $k$ lists
to distinct positions among the last $u$ in $\fall{u}{k}$ ways.
Dividing by $u$ gives the weight in \eqref{jac-u}.
For $u=3$, the weights for $k=1,2,3$ are precisely $1,2,2$.
\end{rmrk}

\subsection{Weighted and direct Lah transforms}

\begin{recall}[Composition of two Lah transforms]
For $a,b\in\Nzero$ and $0\le k\le n$, the analogue of
\eqref{shift} is the first identity of Nyul and
R\'acz~\cite[Theorem~3.11]{NR},
\begin{equation}\label{jac-lah-shift}
 \sum_{j=k}^n(-1)^{j-k}\lah{n}{j}_a\lah{j}{k}_b
 =\binom nk\rise{(2a-2b)}{n-k}.
\end{equation}
Indeed, the inverse $b$-Lah transform followed by the $a$-Lah
transform acts on an exponential generating function $f$ by
\[
 g(t)=\frac{1}{(1+t)^{2b}}f\!\left(\frac{t}{1+t}\right),
 \qquad
 \frac{1}{(1-t)^{2a}}g\!\left(\frac{t}{1-t}\right)
 =\frac{f(t)}{(1-t)^{2(a-b)}}.
\]
Taking $f(t)=t^k/k!$ and comparing coefficients of $t^n/n!$
proves \eqref{jac-lah-shift}. In Maier's notation
\cite[Theorem~4.14(i)]{Maier}, the product is
$R(-1,1;2a)R(1,-1;-2b)=R(-1,-1;2a-2b)$.
Interchanging $a$ and $b$ gives the inverse.
\end{recall}

The weights in \eqref{jac-lah-shift} involve rising factorials. Uygun
and Erdo\u{g}du's rising binomial transform~\cite[Definition~4.1]{UE}
uses $\binom ni k^i$, where $k$ is their sequence parameter.

\begin{prpstn}\label{prop:jac-weighted}
For $a,b\in\Nzero$, put $d=2(a-b)$ and define
\[
 W_n(d)=\sum_{k=0}^n\binom nk\rise{d}{n-k}J_k,\qquad n\ge0.
\]
Then
\begin{equation}\label{jac-weighted}
 W_n(d)=\frac{(-1)^n n!}{3}
   \left(L_n^{(-n-d)}(2)-L_n^{(-n-d)}(-1)\right).
\end{equation}
The inverse is
\begin{equation}\label{jac-weighted-inv}
 J_n=\sum_{k=0}^n\binom nk\rise{(-d)}{n-k}W_k(d).
\end{equation}
\end{prpstn}

\begin{proof}
The finite Laguerre expansion~\cite[Eq.~18.5.12]{DLMF} and
$\binom{-d}{n-k}=(-1)^{n-k}\rise{d}{n-k}/(n-k)!$ give
\[
 (-1)^n n!L_n^{(-n-d)}(x)
 =\sum_{k=0}^n\binom nk\rise{d}{n-k}x^k.
\]
Substituting $x=2$ and $x=-1$ gives \eqref{jac-weighted} by
the Binet formula. Since
\[
 \sum_{n\ge0}W_n(d)\frac{t^n}{n!}
 =\frac{e^{2t}-e^{-t}}{3(1-t)^d},
\]
multiplication by $(1-t)^d$ gives \eqref{jac-weighted-inv}.
\end{proof}

\begin{rmrk}[The direct $r$-Lah transform]\label{rem:jac-direct}
In \eqref{jac-weighted} the Laguerre parameter depends on $n$.
The direct $r$-Lah transform of $J_k$ has fixed parameter $2r-1$.
For $n,r\in\Nzero$ we have
\begin{equation}\label{jac-direct}
 \sum_{k=0}^n\lah{n}{k}_r J_k
 =\frac{n!}{3}\left(L_n^{(2r-1)}(-2)-L_n^{(2r-1)}(1)\right).
\end{equation}
Conversely,
\begin{equation}\label{jac-direct-inv}
 J_n=\frac13\sum_{k=0}^n(-1)^{n-k}\lah{n}{k}_r k!
       \left(L_k^{(2r-1)}(-2)-L_k^{(2r-1)}(1)\right).
\end{equation}
Evaluate \eqref{lah-row} at $2$ and $-1$ and use the Binet
formula. Equation \eqref{lah-inv} gives the inverse.

Equation \eqref{jac-direct} specializes Barry's associated Laguerre
transform~\cite[Sections~5 and~7]{Ba} to the Jacobsthal sequence.
At $r=0$ it gives the classical Lah transform in his Example~8.
With the polynomial extension of \eqref{lah-explicit} to
$r=\tfrac12$, the weights become $\binom nk n!/k!$, giving the
ordinary Laguerre transform in the same example. At $r=1$ we
recover the transform with parameter $\alpha=1$ in Example~9.
\end{rmrk}

\section*{Author contributions}
\textbf{Hamud Ahmed and Ayhan Dil} contributed jointly to
conceptualization, methodology, formal analysis, validation,
writing the original draft, and reviewing and editing the manuscript.

\section*{Funding}
This research received no external funding.

\section*{Declaration of competing interest}
The authors declare that they have no competing interests.

\section*{Data availability}
No datasets were generated or analyzed in this study.

\section*{Declaration of generative AI and AI-assisted technologies in
the manuscript preparation process}
We used ChatGPT and Codex (OpenAI) to improve the language and
exposition, search the literature, shorten some proofs, and assist in
checking the correctness of the results. We take full responsibility for
the content of the manuscript.

\setlength{\bibsep}{4pt plus 1pt minus 1pt}

\end{document}